\documentclass[10pt, a4paper]{amsart} %\documentclass[Ñ¡Ïî±í]{Àà}[°æ±ŸºÅyyyy/mm/dd]
\usepackage[left=2.50cm, right=2.50cm, top=2.50cm, bottom=2.50cm]{geometry} 
\usepackage{amscd, amsfonts, amsmath, amssymb, amsthm, arydshln, fixmath, graphicx, mathrsfs, overpic, tikz, tikz-cd}
\usepackage{hyperref}
\usepackage{cleveref}
\usepackage[all]{xy} %\usepackage[Ñ¡Ïî±í]{ºê°ü}[°æ±ŸºÅyyyy/mm/dd] ÊýÑ§×ÖÌåºê°ü:mathrsfs, amsfonts, amssymb
\usepackage{tikz}
\usepackage{pgfplots}
\pgfplotsset{compat=1.18}
\usepackage{dsfont}
\makeindex

\theoremstyle{definition} %±êÌâÓë±àºÅÎªºÚÌå, ÕýÎÄÎªÕý³£×ÖÌå
\newtheorem{Unity}{Unity}[section] %\newtheorem{¶šÀí»·Ÿ³Ãû}{±êÌâ}[Ö÷ŒÆÊýÆ÷Ãû]
\newtheorem*{Definition*}{Definition} %\newtheorem*{¶šÀí»·Ÿ³Ãû}[ÒÑ¶šÒå¶šÀí»·Ÿ³Ãû]{±êÌâ} ÊÖ¶¯±àºÅ, ²»×Ô¶¯±àºÅ
\newtheorem{Definition}[Unity]{Definition} %\newtheorem{¶šÀí»·Ÿ³Ãû}[ÒÑ¶šÒå¶šÀí»·Ÿ³Ãû]{±êÌâ} Óëµ±Ç°»·Ÿ³¹²ÓÃÍ¬Ò»žöÐòºÅŒÆÊýÆ÷
\newtheorem{Notation}[Unity]{Notation}

\theoremstyle{remark}
\newtheorem{Question}[Unity]{Question}

\theoremstyle{plain} %±êÌâÓë±àºÅÎªºÚÌå, ÕýÎÄÎªÐ±Ìå
\newtheorem*{Theorem*}{Theorem}
\newtheorem{Theorem}[Unity]{Theorem}
\newtheorem{Proposition}[Unity]{Proposition}
\newtheorem{Corollary}[Unity]{Corollary}
\newtheorem{Lemma}[Unity]{Lemma}

\theoremstyle{remark} %±êÌâÓë±àºÅÎªÐ±Ìå, ÕýÎÄÎªÕý³£×ÖÌå
\newtheorem*{Remark*}{Remark}

\newtheorem{Remark}[Unity]{Remark}
\newtheorem{Example}[Unity]{Example}

\numberwithin{Unity}{section}%\numberwithin{ŒÆÊýÆ÷}{Ö÷ŒÆÊýÆ÷}

\newcommand{\Q}{\mathbb{Q}}
\newcommand{\PP}{\mathbb{P}}

\newcommand{\bigtimesS}{
  \mathop{\scalebox{1.8}{$\times$}}
}
\begin{document}

\title{Local Fundamental Group Schemes Of Frobenius-split Varieties}
\author{Lingguang Li}
\address{School of Mathematical Sciences,
Key Laboratory of Intelligent Computing and Applications (Tongji University), Ministry of Education, Shanghai 200092, CHINA}
\email{LiLg@tongji.edu.cn}
\author{Guangan Liu}
\address{School of Mathematical Sciences,
Key Laboratory of Intelligent Computing and Applications (Tongji University), Ministry of Education, Shanghai 200092, CHINA}
\email{lga@tongji.edu.cn}
\begin{abstract}
Let $X$ be a normal projective Frobenius-split variety over an
algebraically closed field of characteristic \(p>0\). We prove that
$\pi^{\mathrm{loc}}(X,x)\simeq D_k\bigl(\operatorname{Pic}(X)[p^\infty]\bigr)\simeq
\left(\varprojlim_{e,[p]}\mu_{p^e}\right)^{g_X}
\times (\mathop{\scalebox{1.8}{$\times$}}_{j=1}^{r} \mu_{p^{b_j}}),$ where $g_X = \operatorname{dim}\operatorname{Alb}(X)$ and $\operatorname{NS}(X)[p^\infty]\simeq\bigoplus_{j=1}^{r}\mathbb Z/p^{b_j}\mathbb Z$ with $b_j\ge 1$.
We realize every group scheme in this classification on a smooth
projective Frobenius-split variety with trivial canonical bundle.
We also show that either a connected projective globally F-regular scheme, or a smooth projective Frobenius-split rationally
chain connected variety has trivial \'etale fundamental group and
trivial local, Nori, and \(S\)-fundamental group schemes. Finally, we prove that a normal projective $\mathbb{Q}$-Gorenstein splinter with semiample anticanonical divisor is globally $F$-regular and RCC. 
\end{abstract}
\maketitle
\tableofcontents

\section{Introduction}

The study of fundamental group schemes provides a natural
framework for understanding finite torsors and vector
bundles in positive characteristic.

The structure of the local fundamental group scheme is
closely related to the behavior of vector bundles under
Frobenius pullback. In particular, its character group
is naturally isomorphic to the $p$-primary torsion
subgroup of the Picard group. It is therefore natural to
ask under what geometric conditions the local fundamental
group scheme is entirely determined by $p$-primary torsion line
bundles.

Frobenius splitting provides a natural setting for this
question. Recall that a variety $X$ is Frobenius-split if
the canonical homomorphism
$\mathcal O_X\to F_{X*}\mathcal O_X$ admits an
$\mathcal O_X$-linear retraction. The interaction between
Frobenius splitting and the Picard group has been studied
by several authors. Sannai and Tanaka investigated the
relationship between $p$-primary torsion line bundles and
direct summands of Frobenius pushforwards of the structure
sheaf \cite{SaTa16}. Ejiri proved that the Albanese variety
of a normal projective Frobenius-split variety is ordinary
\cite[Theorem~1.2]{Eji19}.

In this paper, we study the structure and realization of
local fundamental group schemes of Frobenius-split
varieties and investigate their relationship with
rational chain connectedness.

Our first main result gives an explicit description of
the local fundamental group scheme in terms of the
Albanese variety and the N\'eron--Severi group.
For an abelian group $M$, we denote by
$D_k(M):=\operatorname{Spec}k[M]$ the diagonalizable group
scheme with character group $M$ over a field $k$.

\begin{Theorem}[cf. Theorem~\ref{u:A4.2}]
\label{intro:classification}
Let \(k\) be an algebraically closed field of characteristic
\(p>0\), \(X/k\) a normal connected projective
Frobenius-split variety of dimension $n$, \(x\in X(k)\), \(g_X=\dim\operatorname{Alb}(X)\), \(\operatorname{NS}(X)[p^\infty]\simeq\bigoplus_{j=1}^{r}\mathbb Z/p^{b_j}\mathbb Z\)
with integers \(b_j\ge1\).
Then
\begin{enumerate}
    \item $\operatorname{Pic}(X)[p^\infty]
\simeq
(\mathbb Q_p/\mathbb Z_p)^{g_X}
\oplus
\bigoplus_{j=1}^{r}\mathbb Z/p^{b_j}\mathbb Z;$ 
    \item $\pi^{\mathrm{loc}}(X,x)\simeq D_k\bigl(\operatorname{Pic}(X)[p^\infty]\bigr)
    \simeq
\left(\varprojlim_{e,[p]}\mu_{p^e}\right)^{g_X}
\times (\bigtimesS_{j=1}^{r} \mu_{p^{b_j}} )$. In particular, $\pi^{\mathrm{loc}}(X,x)$ is finite if and only if \(g_X=0\).
    
\end{enumerate}
\end{Theorem}

As a consequence, 
let \(X\) be a normal connected projective
Frobenius-split variety of dimension $n$ over an algebraically closed field $k$ of characteristic
\(p>0\), \(g_X=\dim\operatorname{Alb}(X)\), \(\operatorname{NS}(X)[p^\infty]\simeq\bigoplus_{j=1}^{r}\mathbb Z/p^{b_j}\mathbb Z\)
with \(b_j\ge1\), $N_e(X):=|\operatorname{Pic}(X)[p^e]|$ for any $e\ge 0$. Then Corollary~\ref{cor:NS} gives
$$g_X+r\le n, \quad N_e(X)=p^{eg_X+\sum_j\min(e,b_j)},  \quad N_{e+1}(X)N_{e-1}(X)\le N_e(X)^2 \text{ for any } e\ge 1.$$
Furthermore,  the sequence $(N_e(X))_{e\geq 0}$ determines
the isomorphism class of $\pi^{\mathrm{loc}}(X,x)$ (Corollary~\ref{cor36}), and 
the number of isomorphism classes of vector bundles of
rank $s$ trivialized by $F_X^{e*}$ is
$\binom{N_e(X)+s-1}{s}$ for all integers $s,e \ge 1$ (Proposition~\ref{merged:acyclic}).

The classification in Theorem~\ref{intro:classification}
naturally leads to the realization problem. Our next
result shows that every group scheme appearing in this
classification can be realized by a smooth projective
Frobenius-split variety with trivial canonical bundle.

\begin{Theorem}[cf. Theorem~\ref{u:A23.2}]
\label{intro:realization}
Let $k$ be an algebraically closed field of characteristic
$p>0$. For any integers $g, s\geq 0$ and $b_1, \dots, b_s\geq 1,$  there exists a smooth projective
Frobenius-split variety $X$ with $x\in X(k)$ such that $\omega_{X}\simeq\mathcal O_{X}$ and
\[
\operatorname{Pic}(X)[p^\infty]\simeq (\mathbb Q_p/\mathbb Z_p)^{g}
\oplus
\bigoplus_{j=1}^{s}\mathbb Z/p^{b_j}\mathbb Z, \qquad
\pi^{\mathrm{loc}}(X,x)
\simeq
\left(\varprojlim_{e,[p]}\mu_{p^e}\right)^g
\times\prod_{j=1}^{s}\mu_{p^{b_j}}.
\]
\end{Theorem}

We next turn to rationally chain connected varieties.
Antei and Biswas proved that the Nori fundamental group
scheme of a proper normal rationally chain connected
variety is finite
\cite[Theorem~3.10 and Remark~3.12]{AB16}.
Under the additional assumptions of smoothness and
Frobenius splitting, we obtain the following stronger
conclusion.

\begin{Theorem}[cf. Theorem~\ref{thm:ample-stable-splitting} \& Theorem~\ref{prop:rcc-euler-etale}]
\label{intro:rcc}
Let $k$ be an algebraically closed field of characteristic
$p>0$, $X$ a connected reduced projective scheme over $k$, $x\in X(k)$. Suppose one of the following holds:
\begin{enumerate}
    \item There exist an effective ample Cartier divisor
$D$ on $X$ and an integer $e\geq 1$ such that the natural 
$\mathcal O_X$-linear homomorphism
$ \mathcal O_X\longrightarrow F_{X*}^e\mathcal O_X(D)$
splits;
    \item $X$ is smooth Frobenius-split and rationally chain connected.
\end{enumerate}
Then 
$\chi(X,\mathcal O_X)=1$, $\pi_1^{\mathrm{\acute et}}(X,x)=1$, and
$\pi^{\mathrm S}(X,x)
\simeq\pi^{\mathrm N}(X,x)\simeq\pi^{\mathrm{loc}}(X,x)=1$.
\end{Theorem}

As a consequence, let $X$ be a smooth projective variety over an algebraically closed field $k$ of characteristic $p>0$, $x\in X(k)$.
If $X$ is a Fano threefold and $p>11$, then 
  $  \chi(X,\mathcal O_X)=1,
    \pi_1^{\mathrm{\acute et}}(X,x)=1,\text{ and }
    \pi^{\mathrm S}(X,x)
    \simeq
    \pi^{\mathrm N}(X,x)
    \simeq
    \pi^{\mathrm{loc}}(X,x)=1$ (Corollary~\ref{cor:fano-fregular-fundamental-groups}).

Our final result concerns the geometry of projective
splinters. Recall that a variety $X$ is a splinter if
the natural homomorphism
$\mathcal O_X\to f_*\mathcal O_Y$ splits for every
finite surjective morphism $f:Y\to X$.
Over an $F$-finite field of positive characteristic,
every globally $F$-regular variety is a splinter
\cite[Proposition~3.10]{SplKV}, and every splinter
variety is Frobenius-split.
Krah and Vial proved that proper splinters over an algebraically closed field of positive characteristic have trivial Nori fundamental group
schemes and that positive-dimensional proper splinters
have negative Kodaira dimension \cite[Theorems~8.3(ii) and~9.1]{SplKV}.
More recently, Jovinelly, Lehmann and Riedl proved
that every projective globally $F$-regular variety
is rationally chain connected
\cite[Theorem~1.1]{SplJLR}.
In view of these results, it is natural to ask whether
every projective splinter is rationally chain connected.
We give an affirmative answer when the anticanonical
divisor is semiample.

\begin{Theorem}[cf. Theorem~\ref{thm:splinters-semiample-mori-dream}]
\label{intro:splinter}
Let $k$ be an algebraically closed field of characteristic $p>0$, $X$ a normal projective $\Q$-Gorenstein splinter over $k$. If $-K_X$ is semiample, then $X$ is globally $F$-regular and RCC. 
\end{Theorem}

As a consequence, every positive-dimensional projective
$\mathbb Q$-Gorenstein splinter of Picard number one
is globally $F$-regular and rationally chain connected (Corollary~\ref{cor:splinters-picard-number-one}). We also observe that
\cite[Remark~11.6 and Proposition~11.10(ii)]{SplKV}
provide examples of smooth projective rational surfaces
that are Frobenius-split but fail to be splinters.

Theorems~\ref{intro:classification} and
\ref{intro:realization} together give a complete
description of the group schemes that occur as local
fundamental group schemes of normal projective
Frobenius-split varieties. In particular, the dimension
of the Albanese variety and the $p$-primary torsion
subgroup of the N\'eron--Severi group can be prescribed
independently when the dimension of the variety is
allowed to vary, even under the additional assumption
that the canonical bundle is trivial.

Theorems~\ref{intro:rcc} and \ref{intro:splinter}
further clarify the relationship between Frobenius
splitting, rational chain connectedness and the
splinter property. In particular, the former provides
a geometric criterion for the triviality of the
$S$-fundamental group scheme, while the latter
establishes the equivalence between the splinter
property and global $F$-regularity in the semiample
anticanonical setting.

\section{Preliminaries}

\begin{Definition}
\label{def:local-fundamental-group}
Let $k$ be an algebraically closed field, $X$ a connected reduced proper $k$-scheme,
$x\in X(k)$. 
A vector bundle $E$ on $X$ is called \emph{numerically flat}
if both $E$ and $E^\vee$ are nef, \emph{essentially finite}
if it is trivialized by a torsor under a finite $k$-group
scheme, and \emph{Frobenius-trivial} if the characteristic of $k$ is $p>0$ and
$F_X^{e*}E\simeq\mathcal O_X^{\oplus\operatorname{rk}E}$
for some $e\geq 0$, where $F_X$ is the absolute Frobenius of $X$.

Denote by $\mathcal C^{\mathrm{NF}}(X)$,
$\mathcal C^{\mathrm N}(X)$, and
$\mathcal C^{\mathrm{loc}}(X)$ the corresponding full
subcategories of vector bundles on $X$, respectively.
These are neutral Tannakian categories with fiber functor
$\omega_x=x^*$. Their Tannaka duals
\[
  \pi^\mathrm S(X,x):=\operatorname{Aut}^{\otimes}
  (\omega_x|_{\mathcal C^\mathrm{NF}(X)}),\quad \pi^\mathrm N(X,x):=\operatorname{Aut}^{\otimes}
  (\omega_x|_{\mathcal C^\mathrm N(X)}),\quad \pi^\mathrm{loc}(X,x):=\operatorname{Aut}^{\otimes}
  (\omega_x|_{\mathcal C^\mathrm{loc}(X)}),
\]
are called the \emph{$S$}, \emph{Nori},
and \emph{local fundamental group schemes}, respectively.
\end{Definition}
\begin{Definition}
A Noetherian scheme $X$ is a \emph{splinter} if, for every finite surjective morphism $f:Y\to X$, the $\mathcal{O}_X$-linear map
$\eta_f:\mathcal{O}_X\to f_*\mathcal{O}_Y$ splits.
\end{Definition}
\begin{Definition}
\label{rccsplit:def:frobenius-split}
Let $k$ be a field of characteristic \(p>0\), \(X\) a scheme over $k$,  \(F_X:X\to X\) its absolute
Frobenius morphism. We say that \(X\) is \emph{Frobenius-split} if the 
natural map \(F_X^\#:\mathcal O_X\to F_{X*}\mathcal O_X\) splits \cite[\S1.1]{BrKu05}.
We say that \(X\) is \emph{globally $F$-regular} if, for every effective Cartier divisor $D$, there exists $e>0$ for which
$\mathcal{O}_X\rightarrow F^e_{X*}\mathcal{O}_X(D)$
splits. 
\end{Definition}

\begin{Remark}
Let $X$ be a normal scheme of finite type over an $F$-finite field $k$
of characteristic $p>0$. Then
\[
  \text{globally }F\text{-regular}
  \;\Longrightarrow\;
  \text{splinter}
  \;\Longrightarrow\;
  \text{Frobenius-split}.
\]
The first implication follows from
\cite[Proposition~3.10]{SplKV}. The second follows from the definition of splinter.
\end{Remark}

\begin{Definition}
Let $X$ be a proper variety over an algebraically
closed field $k$.
We say that $X$ is \emph{rationally chain connected}
(RCC) if, for every algebraically closed field
extension $\Omega/k$, any two points of $X(\Omega)$
can be joined by a chain of rational curves
in $X_\Omega$.
\end{Definition}
\begin{Definition}
\label{def:albanese}
Let \(k\) be an algebraically closed field
of characteristic \(p>0\), \(X\) a normal projective \(k\)-variety, \(x\in X(k)\).
The \emph{Albanese variety} \(\operatorname{Alb}(X)\) and the
\emph{Albanese morphism} \(a_X:X\to\operatorname{Alb}(X)\) are
characterized by the following universal property. We have \(a_X(x)=0\),
and for every abelian variety \(A/k\) and every morphism \(f:X\to A\)
with \(f(x)=0\), there is a unique homomorphism of abelian varieties
\(u:\operatorname{Alb}(X)\to A\) such that \(f=u\circ a_X\).
We write \(g_X=\dim\operatorname{Alb}(X)\). The dual abelian variety
of \(\operatorname{Alb}(X)\) is canonically isomorphic to
\((\operatorname{Pic}^0_{X/k})_{\mathrm{red}}\)
\cite[\S4.1]{CTS21}.
\end{Definition}

\begin{Definition}
\label{def:neron-severi}
Let \(k\) be an algebraically closed field
of characteristic \(p>0\), \(X\) a proper variety over $k$. The
\emph{N\'eron--Severi group} of \(X\) is the group of line bundles
on \(X\) modulo algebraic equivalence,
\[
  \operatorname{NS}(X)
  :=\operatorname{Pic}(X)/\operatorname{Pic}^0_{X/k}(k),
\]
where \(\operatorname{Pic}^0_{X/k}(k)\) is the subgroup of line
bundles algebraically equivalent to \(\mathcal O_X\)
\cite[\S4.1]{CTS21}. We write the \(p\)-primary torsion subgroup of
\(\operatorname{NS}(X)\) as
\[
  \operatorname{NS}(X)[p^\infty]
      :=\bigcup_{e\geq1}
        \{\alpha\in\operatorname{NS}(X)\mid p^e\alpha=0\}.
\]
\end{Definition}

\begin{Definition}
\label{rccsplit:def:linearly-reductive}
Let $k$ be a field. An affine group scheme over $k$ is \emph{linearly reductive} if its
finite-dimensional representations are semisimple.
\end{Definition}

\begin{Definition}
\label{rccsplit:def:diagonalizable}
Let $k$ be a field. A $k$-group scheme is \emph{diagonalizable} if it is isomorphic to
$D_k(M):=\operatorname{Spec}k[M]$
for an abelian group $M$, where $k[M]$ is the group algebra.
\end{Definition}

\begin{Lemma}[{\cite[Proposition~2.10 and Lemma~2.8(c)]{AOV08}}]
\label{rccsplit:lem:local-diagonalizable}
Let $k$ be an algebraically closed field, $G$ a finite
connected linearly reductive $k$-group scheme. Then $G$ is
diagonalizable. 
\end{Lemma}

\begin{Lemma}[{\cite[Chapter~XIV, Theorem~4.7]{Milne12}}]
\label{rccsplit:lem:characters}
Let $G$ be an affine group scheme over a field $k$.
Then $G$ is diagonalizable if and only if every
finite-dimensional representation of $G$ over $k$
decomposes as a direct sum of one-dimensional
representations.
\end{Lemma}

\begin{Lemma}
\label{lem:torsion-euler-characteristic}
Let $k$ be a field, $X$ a proper scheme over $k$,
 $L$ a torsion line bundle on $X$.
Then, for every coherent $\mathcal O_X$-module $\mathcal F$,
we have $\chi(X,\mathcal F\otimes L)=\chi(X,\mathcal F).$
\end{Lemma}

\begin{proof}
By the polynomiality of Euler characteristics under
tensor powers of line bundles
\cite[Tag~0DN4]{stacks}, there exists a polynomial
$P(t)\in\mathbb Q[t]$ such that
$P(n)=\chi(X,\mathcal F\otimes L^{\otimes n})$
for every integer $n\geq0$. Choose an integer $m\geq1$ such that
$L^{\otimes m}\simeq\mathcal O_X$.
Then, for every $r\ge 0$ we have
$P(mr)=\chi(X,\mathcal F\otimes L^{\otimes mr})=\chi(X,\mathcal F)$.
Thus $P$ is constant.
Evaluating at $t=1$ yields
$\chi(X,\mathcal F\otimes L)
=
\chi(X,\mathcal F).$
\end{proof}

\section{Structure of local fundamental group schemes}
\label{sec:local-classification}
The main result
of this section is Theorem~\ref{u:A4.2}.

\begin{Lemma}
\label{u:A2.1}
\label{inputII:lem:cohom}
\label{A:g:lem:cohinj}
Let \(k\) be a field of characteristic
\(p>0\), \(X/k\) a Frobenius-split
scheme, \(E,E_1,E_2\) vector bundles on \(X\), \(i\ge0\),
and \(e\ge1\). Then the $e$-fold Frobenius induces the following injective $p^e$-semilinear homomorphisms:
\begin{enumerate}
    \item $H^i(X,E)\hookrightarrow H^i(X,F_X^{e*}E)$; 
    \item $\operatorname{Ext}^i_X(E_1,E_2)\hookrightarrow \operatorname{Ext}^i_X(F_X^{e*}E_1,F_X^{e*}E_2).$
\end{enumerate}
\end{Lemma}
\begin{proof}
Since the natural homomorphism
$\iota:\mathcal O_X\hookrightarrow F_{X*}\mathcal O_X$ is a split injection,
for every $e\geq 1$, its $e$-fold iteration 
$\iota_e:\mathcal O_X\hookrightarrow F_{X*}^e\mathcal O_X$ is also a split injection. Tensoring with the locally free sheaf $E$
and applying the projection formula gives a split injection
\[
E
\hookrightarrow
E\otimes_{\mathcal O_X}F_{X*}^e\mathcal O_X
\simeq
F_{X*}^e(F_{X}^{e*}E).
\]
Consequently, the induced homomorphism
\[
H^i(X,E)\hookrightarrow H^i\bigl(X,F_{X*}^e(F_{X}^{e*}E)\bigr)= H^i(X,F_{X}^{e*}E)
\]
is injective for every $i\geq 0$.

Applying the first assertion to $E= E_1^\vee\otimes E_2$
proves the second assertion.
\end{proof}

\begin{Proposition}
\label{u:C3.3}
\label{inputII:thm:local}
\label{C:prop:semi}
Let \(k\) be an algebraically closed field of characteristic
\(p>0\), \(X\) a connected proper Frobenius-split scheme over $k$, \(x\in X(k)\). Then:
\begin{enumerate}
    \item $ \mathcal  C^{\mathrm{loc}}(X)$ is semisimple;
    \item For any $E\in \mathcal C^{\mathrm{loc}}(X)$, we have $E\simeq\bigoplus_i L_i$, where $L_i\in \operatorname{Pic}(X)[p^{\infty}]$;
    \item There is a canonical isomorphism $\pi^{\mathrm{loc}}(X,x)\simeq D_k\bigl(\operatorname{Pic}(X)[p^\infty]\bigr),$ where $\operatorname{Pic}(X)[p^\infty]$ is the
character group of $\pi^{\mathrm{loc}}(X,x)$.
\end{enumerate}
\end{Proposition}

\begin{proof}

(1). Consider a short exact sequence in $\mathcal C^{\mathrm{loc}}(X)$ representing an element $\xi \in \operatorname{Ext}^1_X(E'',E')$:
\[
0\longrightarrow E'
\longrightarrow E
\longrightarrow E''
\longrightarrow 0,
\]
where $\operatorname{rk}E'=a, \operatorname{rk}E''=b $. Choose $m\geq 1$ such that $F_X^{m*}E'$, $F_X^{m*}E$,
and $F_X^{m*}E''$ are all trivial.
Since 
$H^0(X,\mathcal O_X)=k,$
the pulled-back sequence is a short exact sequence of
trivial bundles, representing an element $F_{X}^{m*}\xi\in \operatorname{Ext}^1_X(F_X^{m*}E'',F_X^{m*}E')$ :
\[
0\longrightarrow\mathcal O_X^{\oplus a}
\longrightarrow\mathcal O_X^{\oplus(a+b)}
\longrightarrow\mathcal O_X^{\oplus b}
\longrightarrow 0,
\]
whose homomorphisms are represented by
matrices over $k$.
The corresponding sequence of $k$-vector spaces splits.
Hence this sequence of vector bundles splits, so $F_{X}^{m*}\xi=0 $.  Lemma~\ref{u:A2.1}
therefore implies $\xi=0$. Thus $ \mathcal  C^{\mathrm{loc}}(X)$ is semisimple.

(2). By \cite[Theorem~7.1]{TonZha19}, $\pi^{\mathrm{loc}}(X,x)$
is pro-local. Hence the monodromy group scheme $G_E$ of $E$
is finite and connected. Its representation category identifies
with the Tannakian subcategory $\langle E \rangle$ of $\mathcal C^{\mathrm{loc}}(X)$.
By (1) the category $\langle E \rangle$ is
semisimple. Thus $G_E$ is finite linearly reductive.
By Lemma~\ref{rccsplit:lem:local-diagonalizable}, $G_E$ is
diagonalizable, and Lemma~\ref{rccsplit:lem:characters}
then gives
\[
E\simeq\bigoplus_{i=1}^{t}L_i
\]
for line bundles $L_i$.
Choose $e\geq 1$ such that
$F_X^{e*}E\simeq\mathcal O_X^{\oplus t}$. Then
$L_i^{\otimes p^e}
\simeq F_X^{e*}L_i
\simeq\mathcal O_X$
for every $i$.  

(3). By Tannaka duality, characters correspond precisely to
isomorphism classes of rank-one objects of
$\mathcal C^{\mathrm{loc}}(X)$.
A line bundle $L$ belongs to $\mathcal C^{\mathrm{loc}}(X)$ if and only if
$F_X^{e*}L\simeq\mathcal O_X $ for some $e\geq 1$,
equivalently, $L\in \operatorname{Pic}(X)[p^\infty].$
So $\operatorname{Pic}(X)[p^\infty]$ is the character group of $\pi^{\mathrm{loc}}(X,x)$.
By (2) and Lemma~\ref{rccsplit:lem:characters}, 
$\pi^{\mathrm{loc}}(X,x)$ is diagonalizable. So $\pi^{\mathrm{loc}}(X,x)\simeq D_k\bigl(\operatorname{Pic}(X)[p^\infty]\bigr).$
\end{proof}

\begin{Proposition}
\label{merged:acyclic}
Let \(k\) be an algebraically closed field of characteristic \(p>0\), \(X\) a connected proper Frobenius-split scheme over $k$, \(e\ge1\) an integer.
Then:
\begin{enumerate}
    \item If \(L\in \operatorname{Pic}(X)[p^e]\), \(L\not\simeq\mathcal O_X\),  then \(H^i(X,L)=0\) for every \(i\ge0\);
    \item For \(s\ge1\), the number of isomorphism classes of rank-\(s\) bundles trivialized by \(F_X^e\) is \(\binom{N_e(X)+s-1}{s}\), where \(N_e(X):=|\operatorname{Pic}(X)[p^e]|\).
\end{enumerate}
\end{Proposition}
\begin{proof}
(1). Since $X$ is Frobenius-split, the projection formula gives
a split injection
\[
  L\hookrightarrow L\otimes F_{X*}^e\mathcal O_X
  \simeq F_{X*}^e(L^{\otimes p^e})
  \simeq F_{X*}^e\mathcal O_X.
\]
Thus both $\mathcal O_X$ and $L$ are direct summands
of $F_{X*}^e\mathcal O_X$. Since $L$ and $L^{-1}$ are nontrivial torsion line bundles, neither has a nonzero global section. Thus 
$\operatorname{Hom}(\mathcal O_X,L)
=\operatorname{Hom}(L,\mathcal O_X)=0$.
Then there is a coherent sheaf $R$ such that
$F_{X*}^e\mathcal O_X
\simeq
\mathcal O_X\oplus L\oplus R.$
Taking cohomology gives
\[
\begin{aligned}
\dim_kH^i(X,F_{X*}^e\mathcal O_X)=\dim_kH^i(X,\mathcal O_X)
&=
\dim_kH^i(X,\mathcal O_X)
+\dim_kH^i(X,L)
+\dim_kH^i(X,R).
\end{aligned}
\]
All these dimensions are finite, because $X$ is proper over $k$.
Hence $H^i(X,L)=0$ for every $i\geq 0$. 

(2). Let \(E\) be a rank-\(s\) vector bundle trivialized
by \(F_X^e\). By Proposition~\ref{u:C3.3}, $E\simeq\bigoplus_{i=1}^s L_i$, where $L_i\in \operatorname{Pic}(X)[p^{\infty}]$. 
Then each summand \(L_i\) is also trivialized
by \(F_X^e\), hence \(L_i^{\otimes p^e}\simeq\mathcal O_X.\)
Conversely, any direct sum of line bundles in
\(\operatorname{Pic}(X)[p^e]\) is trivialized by \(F_X^e\).

Distinct torsion line bundles in $\operatorname{Pic}(X)[p^e]$ have no nonzero homomorphisms
between them by (1), and each
has endomorphism ring \(k\). Their multiplicities in \(E\)
are therefore uniquely determined.
Moreover, by the argument in (1), the direct sum of any
finite collection of pairwise nonisomorphic line bundles
in $\operatorname{Pic}(X)[p^e]$ is a direct summand of
$F_{X*}^e\mathcal O_X$.
Taking fibers at any closed point $x\in X(k)$ gives
\[
  N_e(X)\leq
  \dim_k x^*(F_{X*}^e\mathcal O_X)<\infty.
\]
Hence the required isomorphism classes are indexed by
collections of nonnegative integers
\[
(m_L)_{L\in\operatorname{Pic}(X)[p^e]},
\qquad
\sum_{L\in\operatorname{Pic}(X)[p^e]}m_L=s.
\]
The number of such collections is
\[
\binom{N_e(X)+s-1}{s}.
\]
\end{proof}

\begin{Theorem}
\label{u:A4.2}
\label{inputII:prop:growth}
\label{A:l:prop:growth}
Let \(k\) be an algebraically closed field of characteristic
\(p>0\), \(X\) a normal connected projective
Frobenius-split variety over $k$, \(x\in X(k)\), \(g_X=\dim\operatorname{Alb}(X)\), \(\operatorname{NS}(X)[p^\infty]\simeq\bigoplus_{j=1}^{r}\mathbb Z/p^{b_j}\mathbb Z\)
with \(b_j\ge1\).
Then
\begin{enumerate}
    \item $\operatorname{Pic}(X)[p^\infty]
\simeq
(\mathbb Q_p/\mathbb Z_p)^{g_X}
\oplus
\bigoplus_{j=1}^{r}\mathbb Z/p^{b_j}\mathbb Z;$ 
    \item $\pi^{\mathrm{loc}}(X,x)\simeq D_k\bigl(\operatorname{Pic}(X)[p^\infty]\bigr)
    \simeq
\left(\varprojlim_{e,[p]}\mu_{p^e}\right)^{g_X}
\times (\bigtimesS_{j=1}^{r} \mu_{p^{b_j}} )$. In particular, $\pi^{\mathrm{loc}}(X,x)$ is finite if and only if \(g_X=0\).
    
\end{enumerate}
\end{Theorem}
\begin{proof}
(1). Put \(P_X=(\operatorname{Pic}^0_{X/k})_{\mathrm{red}}\).
We have an exact sequence
$$0\longrightarrow P_X(k)[p^\infty]
\longrightarrow \operatorname{Pic}(X)[p^\infty]
\longrightarrow \operatorname{NS}(X)[p^\infty]
\longrightarrow 0.$$
Indeed, only surjectivity on the right requires explanation.
Let \(c\in \operatorname{NS}(X)[p^\infty]\) be annihilated by \(p^e\) for some $e\ge 0$, and choose a line
bundle \(L\in \operatorname{Pic}(X)\) representing \(c\), i.e., $c=\overline{L}$. Then
\(L^{\otimes p^e}\in P_X(k)\).
Since multiplication by \(p^e\) on the abelian variety \(P_X\)
is surjective on \(k\)-points, there exists \(M\in P_X(k)\)
such that
$M^{\otimes p^e}\simeq L^{\otimes p^e}.$
Thus \(L\otimes M^{-1}\) is a \(p^e\)-torsion line bundle
representing \(c\).

By \cite[Theorem~1.2]{Eji19}, applied with $\Delta=0$,
the Albanese variety of $X$ is ordinary. Its dual abelian variety
\(P_X\) is therefore ordinary, so
$  P_X(k)[p^\infty]
  \simeq (\mathbb Q_p/\mathbb Z_p)^{g_X}.$
This group is divisible and consequently injective in the
category of abelian groups. The preceding exact sequence
therefore splits noncanonically, 
\[
\operatorname{Pic}(X)[p^\infty]
\simeq
(\mathbb Q_p/\mathbb Z_p)^{g_X}
\oplus
\bigoplus_{j=1}^{r}\mathbb Z/p^{b_j}\mathbb Z.
\]

(2). By Proposition~\ref{u:C3.3}, we have
\[
\pi^{\mathrm{loc}}(X,x)
\simeq D_k\bigl(\operatorname{Pic}(X)[p^\infty]\bigr)
\simeq  D_k(\mathbb Q_p/\mathbb Z_p)^{g_X}
\times
(\bigtimesS_{j=1}^{r} D_k(\mathbb Z/p^{b_j}\mathbb Z) )
\simeq (\varprojlim_{e,[p]}\mu_{p^e})^{g_X}
\times
(\bigtimesS_{j=1}^{r} \mu_{p^{b_j}} ),
\]
where $[p]$ denotes the transition map $\mu_{p^{e+1}}\to\mu_{p^e}$ in the inverse system, given by multiplication by $p$. 
Since $\varprojlim_{e,[p]}\mu_{p^e}$ is infinite but $\mu_{p^{b_j}}$ is finite, $\pi^{\mathrm{loc}}(X,x)$ is finite
if and only if \(g_X=0\).
\end{proof}
\begin{Corollary}
\label{cor:NS}
    Let \(k\) be an algebraically closed field of characteristic
\(p>0\), \(X\) a normal connected projective
Frobenius-split variety of dimension $n$,  \(g_X=\dim\operatorname{Alb}(X)\), \(\operatorname{NS}(X)[p^\infty]\simeq\bigoplus_{j=1}^{r}\mathbb Z/p^{b_j}\mathbb Z\)
with \(b_j\ge1\). Then $g_X+r\le n$, 
$N_e(X)=|\operatorname{Pic}(X)[p^e]|=p^{eg_X+\sum_j\min(e,b_j)}$,  and \(N_{e+1}(X)N_{e-1}(X)\le N_e(X)^2\) for any $e\ge 1$.
\end{Corollary}
\begin{proof}
Theorem~\ref{u:A4.2} shows that 
$$\operatorname{Pic}(X)[p^\infty]
\simeq
(\mathbb Q_p/\mathbb Z_p)^{g_X}
\oplus
\bigoplus_{j=1}^{r}\mathbb Z/p^{b_j}\mathbb Z.$$
 Taking \(p^e\)-torsion and computing orders yields
$N_e(X)=|\operatorname{Pic}(X)[p^e]|=p^{eg_X+\sum_{j=1}^{r}\min(e,b_j)}.$

For \(e=1\), by \cite[Lemma~3.3]{SaTa16}, we obtain
$p^{g_X+r}=N_1(X)\le p^n,$
so \(g_X+r\le n\).

For \(e\ge1\), set
$$d_e(X)=\log_p\left(\frac{N_e(X)}{N_{e-1}(X)}\right).$$
The formula for \(N_e(X)\) gives
$d_e=g_X+\#\{j:b_j\ge e\}.$
In particular, \(d_{e+1}\le d_e\), which is equivalent to
\[
N_{e+1}(X)N_{e-1}(X)\le N_e(X)^2.
\]
\end{proof}

\begin{Corollary}
\label{cor36}
    Let \(k\) be an algebraically closed field of characteristic
\(p>0\), \(X, Y\) normal connected projective
Frobenius-split varieties over $k$, $x\in X(k), y\in Y(k)$. Then
$\pi^{\mathrm{loc}}(X,x)\simeq \pi^{\mathrm{loc}}(Y,y)$ if and only if $N_e(X)=N_e(Y)$ for every integer $e\ge 0$.

\end{Corollary}
\begin{proof}
Theorem~\ref{u:A4.2} gives that for any such variety $Z$ and $z\in Z(k)$, 
$$\operatorname{Pic}(Z)[p^\infty]
\simeq
(\mathbb Q_p/\mathbb Z_p)^{g_Z}
\oplus
\bigoplus_{j=1}^{r}\mathbb Z/p^{b_j^Z}\mathbb Z.$$
Applying Corollary~\ref{cor:NS} we have immediately that for all $e\ge 0$, $N_e(Z)$ is determined by $\pi^{\mathrm{loc}}(Z,z).$
Set $$d_e(Z)=\log_p\left(\frac{N_e(Z)}{N_{e-1}(Z)}\right)$$ for $e\ge 1.$
The eventual value of \(d_e(Z)\) is \(g_Z\), and
$d_e(Z)-d_{e+1}(Z)=\#\{j:b_j^Z=e\}.$
Thus the sequence \((N_e(Z))_{e\ge0}\) determines \(g_Z\)
and all the elementary divisors of \(\operatorname{NS}(Z)[p^\infty]\simeq \bigoplus_{j=1}^{r}\mathbb Z/p^{b_j^Z}\mathbb Z\), and hence
determines the isomorphism class of
\(\pi^{\mathrm{loc}}(Z,z)\).

\end{proof}

\begin{Proposition}
\label{prop:nonzero-euler-local}
Let $k$ be an algebraically closed field of characteristic $p>0$,
$X$ a connected proper Frobenius-split scheme over $k$,
and $x\in X(k)$.
If $\chi(X,\mathcal O_X)\neq 0$, then
$\pi^{\mathrm{loc}}(X,x)=1$.
\end{Proposition}

\begin{proof}
Suppose that $L\in\operatorname{Pic}(X)[p^\infty]$
is nontrivial. By Proposition~\ref{merged:acyclic}(1)
and Lemma~\ref{lem:torsion-euler-characteristic}, we have
\[
    0=\chi(X,L)=\chi(X,\mathcal O_X),
\]
a contradiction.
Thus $\operatorname{Pic}(X)[p^\infty]=0$,
and Proposition~\ref{u:C3.3}(2) implies that every
$F$-trivial vector bundle on $X$ is trivial.
Hence $\pi^{\mathrm{loc}}(X,x)=1$.
\end{proof}

We next give a sufficient condition for the triviality of
the Nori fundamental group scheme in terms of stable
Frobenius splitting along an ample divisor.

\begin{Theorem}
\label{thm:ample-stable-splitting}
Let $k$ be an algebraically closed field of characteristic
$p>0$, $X$ a connected reduced projective scheme over $k$,
and $x\in X(k)$.
Suppose that there exist an effective ample Cartier divisor
$D$ on $X$ and an integer $e\geq 1$ such that the natural
homomorphism
\[
    \mathcal O_X\longrightarrow F_{X*}^e\mathcal O_X(D)
\]
admits an $\mathcal O_X$-linear retraction.
Then
$$  \chi(X,\mathcal O_X)=1,
    \pi_1^{\mathrm{\acute et}}(X,x)=1,
    \text{ and }
    \pi^{\mathrm S}(X,x)
    \simeq
    \pi^{\mathrm N}(X,x)
    \simeq
    \pi^{\mathrm{loc}}(X,x)=1.$$
\end{Theorem}
\begin{proof}
Set $q=p^e$, $a_0=0$, and
$  a_n=1+q+\cdots+q^{n-1}$
for $n\geq 1$.
Tensoring the given split injection with
$\mathcal O_X(a_nD)$ and applying the projection
formula, we obtain a split injection
\[
  \mathcal O_X(a_nD)
  \hookrightarrow 
  F_{X*}^e\mathcal O_X(D)\otimes \mathcal O_X(a_nD)
  \simeq
  F_{X*}^e\mathcal O_X((1+qa_n)D)
  =F_{X*}^e\mathcal O_X(a_{n+1}D).
\]
Applying $F_{X*}^{ne}$ and composing the resulting injections, we obtain a split injection for every $n\ge 1$,
$$ \mathcal O_X \hookrightarrow F_{X*}^{e}\mathcal O_X(D)\hookrightarrow F_{X*}^{2e}\mathcal O_X(a_2D)\hookrightarrow\cdots \hookrightarrow F_{X*}^{(n-1)e}\mathcal O_X(a_{n-1}D)
  \hookrightarrow F_{X*}^{ne}\mathcal O_X(a_nD).$$

Let $E$ be a numerically flat vector bundle of rank $r$ on $X$.
Tensoring this splitting with $E$, we obtain 
the following injection on cohomology for every $i>0$ and $n\geq 1,$
\[
  H^i(X,E)\hookrightarrow  H^i\bigl(X, E\otimes F_{X*}^{ne}\mathcal O_X(a_nD)\bigr)\simeq
  H^i\bigl(X,F_X^{ne*}E\otimes\mathcal O_X(a_nD)\bigr).
\]

Since numerical flatness is preserved under pullback,
$F_X^{ne*}E$ is numerically flat of rank $r$ for every
$n\geq 1$. By \cite[Corollary~3.7]{FL22}, the family
$  \bigl\{F_X^{ne*}E\mid n\geq 1\bigr\}$
is bounded.
Since $D$ is ample, uniform Serre vanishing for bounded
families implies that we may choose $n$ sufficiently large so that
$  H^i\bigl(X,F_X^{ne*}E\otimes\mathcal O_X(a_nD)\bigr)=0$
for all $i>0$. Consequently, the preceding injection gives $H^i(X,E)=0$ for every $i>0$. Since $H^0(X,\mathcal O_X)=k$,
we obtain $\chi(X,\mathcal O_X)=1$.
Hence, by \cite[Theorem~3.13, $(1)\Rightarrow(5)$]{FL22},
\[
  h^0(X,E)=\chi(X,E)=r\chi(X,\mathcal O_X)=r.
\]
Choosing a basis of $H^0(X,E)$ gives a morphism
$  \varphi\colon\mathcal O_X^{\oplus r}\longrightarrow E$
which induces an isomorphism on global sections.
Since the category of numerically flat vector bundles
is abelian \cite[\S2.1]{Lan12}, both $\ker\varphi$ and
$\operatorname{coker}\varphi$ are numerically flat.
By the preceding argument, we have
$  \operatorname{rk}(\ker\varphi)
  =h^0(X,\ker\varphi)=0.$
Consequently, $\operatorname{rk}(\operatorname{coker}\varphi)=0$
as well. Thus $\varphi$ is an isomorphism, and hence
$E\simeq\mathcal O_X^{\oplus r}$.

Thus $\pi^{\mathrm S}(X,x)=1$. As the Nori and \'etale
fundamental group schemes are quotients of $\pi^{\mathrm S}(X,x)$
and $\pi^{\mathrm{loc}}(X,x)$ is a quotient of $\pi^{\mathrm N}(X,x)$,
all the remaining assertions follow.
\end{proof}

\section{Realization of local fundamental group schemes}
\begin{Lemma}
\label{freeactionY}
Let \(k\) be an algebraically closed field of characteristic \(p>0\). There exists a smooth projective Frobenius-split 
variety \(Y\) of dimension $\ge 2$ with free $C_p$-action, such that
\[
  \omega_Y\simeq\mathcal O_Y,\qquad
  H^1(Y,\mathcal O_Y)=0,\qquad
  \operatorname{Pic}(Y)\simeq \mathbb Z.
\]
\end{Lemma}
\begin{proof}

Set $c\ge 1 $, \(N=cp\), $R=k[x_{i,t}]$, where $1\leq i\leq c, t\in\mathbb Z/p\mathbb Z,$ write \(\mathbb P^{N-1}_k=\operatorname{Proj}(R)\).
Let \(C_p=\langle\sigma\rangle\) act on $\mathbb P^{N-1}_k$ by
$  \sigma^*x_{i,t}=x_{i,t+1},$
whose reduced fixed locus is
\[
  \Sigma=
  \{(x_{i,t})_{1\leq i\leq c, t\in\mathbb Z/p\mathbb Z}
  | x_{i,0}=\cdots=x_{i,p-1}\text{ for every }i\}
  \simeq\mathbb P^{c-1}_k,
\]
and every geometric point outside \(\Sigma\) has trivial stabilizer.
Write
\[
  V=H^0(\mathbb P^{N-1}_k,\mathcal O(p))^{C_p}.
\]

\noindent\textbf{Step 1.} There exists a nonempty open subset $ U_1 \subset V^c :=\bigoplus_{i=1}^cV$ such that for any tuple $(f_1,\ldots,f_c)\in U_1$, $Y=Z(f_1,\ldots,f_c)$ is smooth at every point $z\in Y\setminus \Sigma$.

For every linear form
$\ell\in H^0(\mathbb P^{N-1}_k,\mathcal O(1))$,
consider its norm
\[
\operatorname{Nm}(\ell)
=\prod_{a=0}^{p-1}\sigma^{a*}\ell\in V.
\]
For any closed point $z\in\mathbb P^{N-1}_k$,
choosing $\ell\in H^0(\mathbb P^{N-1}_k,\mathcal O(1))$ nonvanishing at every point of
the orbit of $z$ gives
$\operatorname{Nm}(\ell)(z)\neq 0$.
Hence $V$ is base-point-free.

For a point $z\notin\Sigma$, consider the set $$L_z=\{\ell\in H^0(\mathbb P^{N-1}_k,\mathcal O(1)): \ell(z)=0\text{ but }\ell(\sigma^{a}z)\neq 0 \text{ for } 0<a<p\}.$$ The set $L_z$ is a nonempty open subset of $\{\ell\in H^0(\mathbb P^{N-1}_k,\mathcal O(1)): \ell(z)=0\}$. The differentials of its elements span the cotangent space \(T_z^*\mathbb P^{N-1}\).
We have for any $\ell \in L_z,$
$$\operatorname{Nm}(\ell)(z)=0,\qquad
d\operatorname{Nm}(\ell)_z
=
\left(\prod_{a=1}^{p-1}
\sigma^{a*}\ell(z)\right)d\ell_z.$$

Since $ \left(\prod_{a=1}^{p-1}
\sigma^{a*}\ell(z)\right)\neq 0$, as \(\ell\) varies in $L_z$,  the differentials $ d\operatorname{Nm}(\ell)_z $ span \(T_z^*\mathbb P^{N-1}\). Thus with \(V_z=\{f\in V:f(z)=0\}\), the differential map
$V_z\longrightarrow T_z^*\mathbb P^{N-1} : f\longmapsto df_z
$ is surjective.

Define the incidence variety
\[
\mathcal I=
\left\{
(z,(f_1,\ldots,f_c))\in
(\mathbb P^{N-1}_k\setminus\Sigma)\times V^c
\ \middle|\
\begin{array}{l}
f_i(z)=0,\quad 1\leq i\leq c,\\
\operatorname{rank}(df_1(z),\ldots,df_c(z))<c
\end{array}
\right\}.
\]
Let
$\pi_1:\mathcal I\longrightarrow
\mathbb P^{N-1}_k\setminus\Sigma
$ and $
\pi_2:\mathcal I\longrightarrow V^c$
be the natural projections.
Since $V$ is base-point-free,
the conditions
$f_1(z)=\cdots=f_c(z)=0$
impose $c$ independent linear conditions.
Since the differential map
$V_z\longrightarrow T_z^*\mathbb P^{N-1} $ is surjective, the differentials
$df_1(z),\ldots,df_c(z)$ vary independently
in an $(N-1)$-dimensional vector space.
The determinantal locus of $c\times(N-1)$
matrices of rank at most $c-1$ has codimension
$(c-(c-1))(N-1-(c-1))=N-c$ by \cite[Theorem~2.5]{BrVe88}.
Consequently,
$\dim\pi_1^{-1}(z)
=\dim(V^c)-c-(N-c)$. Therefore
\[
\dim\mathcal I
\leq
\dim(\mathbb P^{N-1}_k\setminus\Sigma)
+\dim(V^c)-c-(N-c)\\
=(N-1)+\dim(V^c)-c-(N-c)\\
=\dim(V^c)-1.
\]
In particular,
$\dim\overline{\pi_2(\mathcal I)}
\leq\dim\mathcal I<\dim(V^c).$

Thus
$U_1:=V^c\setminus\overline{\pi_2(\mathcal I)}$
is a nonempty open subset of $V^c$.
For every $(f_1,\ldots,f_c)\in U_1$,
 $Z(f_1,\ldots,f_c)$
is smooth of codimension $c$ outside $\Sigma$ by the Jacobian criterion \cite[Tag~00T7]{stacks}.

\noindent\textbf{Step 2.} Let $U_2:=\{ (f_1,\ldots,f_c)\in V^c \mid Z(f_1,\ldots,f_c)\cap\Sigma=\emptyset\}$. Then $U_2$ is a nonempty open subset of $V^c$.

To see this, consider the invariant forms
\[
  g_i
  =\prod_{t\in\mathbb Z/p\mathbb Z}x_{i,t}\in V,
  \qquad 1\leq i\leq c.
\]
These forms satisfy $Z(g_1,\ldots,g_c)\cap\Sigma=\emptyset.$ Thus $(g_1,\ldots,g_c)\in U_2.$
 
The complement of $U_2$ is the image of the closed incidence locus of common zeros in $\Sigma\times V^c$ under the projective projection to $V^c$, hence is closed.

\noindent\textbf{Step 3.} Let $U_3=\{(f_1,\ldots,f_c)\in V^c\mid \text{the coefficient of } \prod_{i,t}x_{i,t}^{p-1}
\text{ in } (f_1\cdots f_c)^{p-1} \text{ is nonzero}\}$. Then $U_3\subset V^c$ is nonempty and open and for any $(f_1,\ldots,f_c)\in U_3 $,  $Z(f_1,\ldots,f_c)$ is Frobenius-split. 

Indeed, $U_3\subset V^c$ is open since its complement is obviously closed. It is nonempty since $(g_1,\ldots,g_c)\in U_3$.
For any $(f_1,\ldots,f_c)$, put \(I=(f_1,\ldots,f_c)\subset R\), where $R=k[x_{i,t}]$.
Let \(T\colon F_*R\to R\) denote the standard \(R\)-linear Frobenius
trace \cite[Lemma~1.3.6]{BrKu05}. For \(\lambda\in k\) and
nonnegative integers \(b_{i,t}\), it is given on monomials by
\[
T\!\left(F_*\!\left(\lambda\prod_{i,t}x_{i,t}^{b_{i,t}}\right)\right)
=
\begin{cases}
\displaystyle
\lambda^{1/p}\prod_{i,t}x_{i,t}^{(b_{i,t}-(p-1))/p},
& \text{if } b_{i,t}\equiv p-1\pmod p
  \text{ for every }(i,t),\\[6pt]
0, & \text{otherwise.}
\end{cases}
\]
Set $\tilde f=(f_1\cdots f_c)^{p-1}$ and define the $R$-linear map
$$ \psi_{\tilde{f}}\colon F_*R\to R,\quad \psi_{\tilde{f}}(F_*h)=T(F_*(\tilde{f}h))\text{ for any } h\in R. $$  
Normalize this map by setting
$$\varphi_{\tilde{f}}:=\psi_{\tilde{f}}(F_*1)^{-1}\psi_{\tilde{f}}\colon F_*R\to R,$$
where $\psi_{\tilde{f}}(F_*1)\in k^* $ is exactly the $p$-th root of the nonzero coefficient of $\prod_{i,t}x_{i,t}^{p-1}$ in  $(f_1\cdots f_c)^{p-1}$ since $(f_1, \ldots, f_c)\in U_3.$
Thus \(\varphi_{\tilde{f}}\) is a graded Frobenius splitting of \(R\).
For every $h\in R$ and $1\leq i\leq c$,
\[
\begin{aligned}
\psi_{\tilde{f}}(F_*(f_i h))
=T\left(F_*
\left(f_i^p h\prod_{j\neq i}f_j^{p-1}\right)\right)
=f_i\,T\left(F_*
\left(h\prod_{j\neq i}f_j^{p-1}\right)\right)
\in I.
\end{aligned}
\]
Thus \(\varphi_{\tilde{f}}(F_*I)\subseteq I\), so this Frobenius splitting is
compatible with the homogeneous ideal \(I\).
By \cite[Lemma~2.7]{LT11}, \(Y=\operatorname{Proj}(R/I)\)
is compatibly split in \(\operatorname{Proj}(R)=\mathbb P^{N-1}_k\).
In particular, \(Z(f_1,\ldots,f_c)\) is Frobenius-split.

\noindent\textbf{Step 4.} Let $c\ge \left\lceil\frac{4}{p-1}\right\rceil$. Since \(V^c\) is irreducible, $U_1\cap U_2\cap U_3$ is nonempty. We prove that for any tuple $(f_1,\ldots,f_c) $ in $U_1\cap U_2\cap U_3$ , $Y=Z(f_1,\ldots,f_c)\subseteq\mathbb P^{N-1}_k$ satisfies all the desired properties.

By definition, $Y$ is a smooth complete intersection in \(\mathbb P^{N-1}_k\) of dimension \(N-c-1\ge 3\) on which $C_p$ acts freely. We have
\[
  H^0(Y,\mathcal O_Y)=k,\quad
  H^1(Y,\mathcal O_Y)=0, \quad
  \omega_Y
  \simeq\mathcal O_Y(-N+cp)
  \simeq\mathcal O_Y.
\]
The Grothendieck--Lefschetz theorem for Picard groups \cite[Exp.~XII, Corollaire~3.7]{SGA2},
applied to $Y$, gives
\[
  \operatorname{Pic}(Y)
  =\mathbb Z[\mathcal O_Y(1)]
  \simeq \mathbb Z.
\] 
\end{proof}
\begin{Proposition}
\label{prop:cyclic-p-primary-torsion}
Let \(k\) be an algebraically closed field of characteristic \(p>0\).
For every integer \(b\geq 1\), there exists a smooth projective
Frobenius-split variety \(X/k\) such that
\[
  \operatorname{Pic}(X)[p^\infty]
  \simeq\mathbb Z/p^b\mathbb Z,
  \qquad
  \omega_X\simeq\mathcal O_X,
 \qquad
  \operatorname{Alb}(X)=0.
\]
\end{Proposition}
\begin{proof}
Put \(m=p^b\), \(r=p^{b-1}\).

\noindent\textbf{Step 1.} We first construct the desired variety $X$.

By Lemma~\ref{freeactionY}, fix a smooth projective Frobenius-split variety $Y$ of dimension $\ge 2$ with free action of $C_p=\langle\sigma\rangle$, such that
\[
  \omega_Y\simeq\mathcal O_Y,\qquad
  H^1(Y,\mathcal O_Y)=0,\qquad
  \operatorname{Pic}(Y)\simeq \mathbb Z.
\] 
Define an automorphism $\tau$ of $Y^r$ by
$  \tau(y_1,\ldots,y_r)
  =(\sigma y_r,y_1,\ldots,y_{r-1}).$
Then
\[
  \tau^r=\sigma\times\cdots\times\sigma,
  \qquad \tau^m=1.
\]
It follows that \(\tau\) has order \(m\), and $\langle\tau\rangle\simeq C_m$.
Its order-\(p\) subgroup $ \langle\tau^r \rangle$ acts freely, and every nontrivial
subgroup of \(C_m\) contains this subgroup.
Hence \(\tau\) defines a free \(C_m\)-action on \(Y^r\).

Let $E$ be an ordinary elliptic curve over $k$.
Consider the difference-coordinate homomorphism
\[
  E^m\longrightarrow E^{m-1},\qquad
  (z_0,\ldots,z_{m-1})
  \longmapsto
  (z_1-z_0,\ldots,z_{m-1}-z_0),
\]
which is surjective with kernel \(\Delta E:=\{ (a,\ldots, a)\in E^m \}\).
Set
\[
  B=E^m/\Delta E.
\]
Then \(B\simeq E^{m-1}\) is an ordinary abelian variety, so \(\omega_B\simeq\mathcal O_B\) and \(B\) is Frobenius-split.

Let \(\rho\colon E^m\to E^m\) be the cyclic permutation
\[
\rho(z_0,z_1,\ldots,z_{m-1})
=(z_1,\ldots,z_{m-1},z_0)
\]
whose fixed-point subscheme is \(\Delta E\). It therefore induces an automorphism of \(B\), defining a $C_m$-action on $B$.

Define
$$ Z=Y^r\times B$$ with action by
 $ G=\langle(\tau,\rho)\rangle\simeq C_m$,
 which is free because the action by $\langle\tau \rangle$ on \(Y^r\) is free.
 Let $$X=Z/G=(Y^r\times B)/\langle(\tau,\rho)\rangle,$$ 
 we now verify the asserted properties of $X$.
  Since $Z$ is smooth projective with free $G$-action, the variety \(X\) is smooth projective, and the quotient map
$  q:Z\rightarrow X$
is a finite \'etale $G$-torsor.

\noindent\textbf{Step 2.} We show that $X$ is Frobenius-split.

 Products of Frobenius-split varieties over a perfect field are Frobenius-split. So \(Z\) is
Frobenius-split and similarly \(\omega_Z\simeq\mathcal O_Z\).
Finite Frobenius duality \cite[Proposition~1.3.7 and Theorem~1.3.8]{BrKu05} gives
\[
  \dim_k\operatorname{Hom}_{\mathcal O_Z}
    (F_{Z*}\mathcal O_Z,\mathcal O_Z)
  =
  h^0(Z,\omega_Z^{1-p})=1.
\]
Moreover, for any Frobenius splitting $\varphi_Z$, we have
$\varphi_Z(F_*1)=1,$ hence the Frobenius splitting of $Z$ is unique. For any \(g\in G\), since \(g:Z\to Z\) is an automorphism and commutes with Frobenius, conjugation by $g$ transports \(\varphi_Z\) to another splitting on \(Z\) and uniqueness forces it to equal \(\varphi_Z\). So for any open $U\subset Z$ and $h\in \mathcal{O}_Z(U)$, we have
\[
\varphi_Z\!\left(F_*(g^*h)\right)
=g^*\!\left(\varphi_Z(F_*h)\right).
\]
This shows that the splitting $\varphi_Z$ sends \(G\)-invariant functions to \(G\)-invariant functions. Hence the Frobenius splitting $\mathcal{O}_Z\hookrightarrow F_{Z*}\mathcal{O}_Z\xrightarrow{\varphi_Z}\mathcal{O}_Z$ induces a splitting $$(q_{*}\mathcal{O}_Z)^G\hookrightarrow (q_{*}F_{Z*}\mathcal{O}_Z)^G\rightarrow(q_{*}\mathcal{O}_Z)^G.$$
Since \(q\) is a finite \'etale \(G\)-torsor, the Frobenius square below is Cartesian by \cite[Tag~0EBS]{stacks},
\[
\begin{tikzcd}[row sep=large, column sep=large]
  Z \arrow[r, "q"]
    \arrow[d, "F_Z"']
  & X \arrow[d, "F_X"] \\
  Z \arrow[r, "q"']
  & X
\end{tikzcd}
\]
thus we have $$q^*F_{X*}\mathcal{O}_X\simeq F_{Z*}q^*\mathcal{O}_X \simeq F_{Z*}\mathcal{O}_Z.$$  Applying $q_*$ and then taking $G$-invariants yields
 $$  F_{X*}\mathcal{O}_X \simeq (q_*q^*F_{X*}\mathcal{O}_X)^G \simeq  (q_*F_{Z*}\mathcal{O}_Z)^G. $$
Moreover, $\mathcal{O}_X\simeq (q_{*}\mathcal{O}_Z)^G$, thus $X$ admits the Frobenius splitting:
$$\mathcal{O}_X\hookrightarrow F_{X*}\mathcal{O}_X\rightarrow\mathcal{O}_X.$$

\noindent\textbf{Step 3.} Compute the p-primary torsion  $\operatorname{Pic}(X)[p^\infty]
  \simeq\mathbb Z/p^b\mathbb Z$, deduce that \(\omega_X\simeq\mathcal O_X\) and $\operatorname{Alb}(X)=0$.
  
Since \(q\colon Z\to X\) is a \(G\)-torsor, descent of line bundles
identifies \(\operatorname{Pic}(X)\) with \(\operatorname{Pic}^G(Z)\).
Under this identification, forgetting the \(G\)-linearization gives
the pullback \(q^*\colon \operatorname{Pic}(X)\to\operatorname{Pic}(Z)^G\).
Equivariant descent gives the exact sequence (see \cite[\S~7.2, Remark~7.2]{Dol03})
\[
\begin{aligned}
  0&\longrightarrow \operatorname{Hom}(G,k^\times)
  \longrightarrow\operatorname{Pic}(X)
  \xrightarrow{q^*}\operatorname{Pic}(Z)^G\longrightarrow H^2(G,k^\times).
\end{aligned}
\]
Since \(G=\langle(\tau, \rho)\rangle\) has order \(m=p^b\), every character
\(\chi\colon G\to k^\times\) satisfies \(\chi((\tau, \rho))^m=1\).
As \(\chi((\tau, \rho))^m-1=(\chi((\tau, \rho))-1)^m\) in characteristic \(p\), we obtain
\(\chi((\tau, \rho))=1\). Thus \(\operatorname{Hom}(G,k^\times)\) is trivial.
Moreover, since \(G\) acts
trivially on \(k^\times\) and \(k\) is algebraically closed, the cyclic group cohomology formula gives
\(H^2(G,k^\times)=k^\times/(k^\times)^m=1\).
Hence pullback induces an isomorphism $$q^*\colon\operatorname{Pic}(X)\xrightarrow{\sim}\operatorname{Pic}(Z)^G.$$

The equality \(H^1(Y,\mathcal O_Y)=0\) implies
\(\operatorname{Alb}(Y)=0\) by Picard--Albanese duality and the tangent-space description of the Picard scheme.
Since $\operatorname{Alb}(Y)=0$, repeated application
of \cite[\S5.7.1]{CTS21} gives
\[
  \operatorname{Pic}(Z)\simeq \operatorname{Pic}(Y)^{\oplus r}\oplus\operatorname{Pic}(B)
  \simeq\mathbb{Z}^r
       \oplus\operatorname{Pic}(B).
\]
Since \(\mathbb{Z}^r\) and
\(\operatorname{NS}(B)\) are torsion-free,  we obtain the following
$G$-equivariant isomorphisms:
\[
  \operatorname{Pic}(Z)[p^\infty]
  \simeq \operatorname{Pic}(B)[p^\infty]
  \simeq \operatorname{Pic}^0_{B/k}(k)[p^\infty]
  \simeq B^\vee(k)[p^\infty].
\]
Dualizing the defining exact sequence of $B$,
$0\rightarrow E\xrightarrow{\delta}E^m\xrightarrow{\pi}B\rightarrow0,$ we obtain the exact sequence
\[
0\longrightarrow B^\vee\xrightarrow{\pi^\vee}(E^m)^\vee
\xrightarrow{\delta^\vee}E^\vee\longrightarrow0,
\]
where the morphism $\delta^\vee$ is induced by the pullback $(E^m)^\vee\simeq \operatorname{Pic}^0_{E^m/k}\xrightarrow{\delta^*}  \operatorname{Pic}^0_{E/k}\simeq E^\vee $.
Since the principal polarization gives isomorphism \(E\simeq E^\vee\) and \(E^m\simeq (E^\vee)^m\), the induced morphism $\Sigma: E^m\simeq (E^m)^\vee\xrightarrow{\delta^\vee} E^\vee\simeq E$ sends the point
$(a_0,\ldots,a_{m-1})\in E^m$ to the sum $ a_0+\cdots+a_{m-1}$. Hence we have
$$  B^\vee
  \simeq
  \ker\left(E^m\xrightarrow{\ \sum\ }E\right).$$
Under the above identification, the dual automorphism
$\rho^\vee$ acts by the inverse cyclic permutation
of the coordinates. Hence the fixed subgroup scheme is
$$  (B^\vee)^{\langle\rho^\vee\rangle}
  =
  \{(a,\ldots,a)\in E^m~|~ma=0\}
  \simeq E[m].$$
Taking \(G\)-invariants yields
\[
\begin{aligned}
  \operatorname{Pic}(X)[p^\infty]
  \simeq
  \operatorname{Pic}(Z)^G[p^\infty]
  \simeq
  \operatorname{Pic}(Z)[p^\infty]^G
  \simeq
  \bigl(B^\vee(k)[p^\infty]\bigr)^{\langle\rho^\vee\rangle}
  \simeq 
  (B^\vee)^{\langle\rho^\vee\rangle}(k)[p^\infty]
  \simeq 
  E[m](k)
  \simeq\mathbb Z/p^b\mathbb Z.
\end{aligned}
\]

Since \(q\) is finite \'etale,
$  q^*\omega_X\simeq\omega_Z \simeq \mathcal O_Z \simeq q^*\mathcal O_X.$
The injectivity of $q^*$ on Picard groups implies
\(\omega_X\simeq\mathcal O_X\).

Since $\operatorname{Pic}(X)[p^\infty]\simeq\mathbb Z/p^b\mathbb Z$, by Theorem~\ref{u:A4.2} we have $g_X=\operatorname{dim}\operatorname{Alb}(X)=0$, hence $\operatorname{Alb}(X)=0$.
\end{proof}

\begin{Theorem}
\label{u:A23.2}
\label{inputII:thm:realization}
\label{A:l:thm:realization}
Let $k$ be an algebraically closed field of characteristic
$p>0$. For any integers $g, s\geq 0$ and $b_1, \dots, b_s\geq 1$, there exists a smooth projective
Frobenius-split variety $X$ with $x\in X(k)$ such that $\omega_{X}\simeq\mathcal O_{X}$ and 
\[
\operatorname{Pic}(X)[p^\infty]\simeq (\mathbb Q_p/\mathbb Z_p)^{g}
\oplus
\bigoplus_{j=1}^{s}\mathbb Z/p^{b_j}\mathbb Z, \qquad
\pi^{\mathrm{loc}}(X,x)
\simeq
\left(\varprojlim_{e,[p]}\mu_{p^e}\right)^g
\times\prod_{j=1}^{s}\mu_{p^{b_j}}.
\]

\end{Theorem}
\begin{proof}
Choose an ordinary elliptic curve \(E/k\). Then \(E\) is Frobenius-split  and
\(\omega_E\simeq\mathcal O_E\).
For each $j=1,\ldots, s$, 
Proposition~\ref{prop:cyclic-p-primary-torsion} yields a smooth projective Frobenius-split variety \(X_j\) with
\[
  \omega_{X_j}\simeq\mathcal O_{X_j},\qquad
  \operatorname{Alb}(X_j)=0,\qquad
  \operatorname{Pic}(X_j)[p^\infty]
    \simeq \mathbb Z/p^{b_j}\mathbb Z.
\]
Set
\[
  X=E^g\times_k X_1\times_k\cdots\times_k X_s.
\]
Then \(X\) is smooth projective Frobenius-split and \(\omega_X\simeq\mathcal O_X\).
We also have
\[
  \operatorname{Alb}(X)
  \simeq \operatorname{Alb}(E)^g
         \times_k\prod_{j=1}^s\operatorname{Alb}(X_j)
  \simeq E^g.
\]
Since $\operatorname{Alb}(X_j)=0$ for every $j$, repeated application of \cite[\S5.7.1]{CTS21} gives
\[
  \operatorname{Pic}(X)=\operatorname{Pic}(E^g\times_k X_1\times_k\cdots\times_k X_s)\simeq \operatorname{Pic}(E^g)\oplus \operatorname{Pic}(X_1)\oplus\cdots\oplus \operatorname{Pic}(X_s).
\]
Moreover, since $\operatorname{NS}(E^g)$ is torsion-free, we have 
$\operatorname{Pic}(E^g)[p^\infty]
=\operatorname{Pic}^0_{E^g/k}(k)[p^\infty]
\simeq (E^\vee(k)[p^\infty])^g
\simeq(\mathbb Q_p/\mathbb Z_p)^g.$
 Hence $$\operatorname{Pic}(X)[p^\infty]\simeq \operatorname{Pic}(E^g)[p^\infty]\oplus \operatorname{Pic}(X_1)[p^\infty]\oplus\cdots\oplus \operatorname{Pic}(X_s)[p^\infty]\simeq (\mathbb Q_p/\mathbb Z_p)^{g}
\oplus
\bigoplus_{j=1}^{s}\mathbb Z/p^{b_j}\mathbb Z.$$
By Theorem~\ref{A:l:prop:growth}(2), for every \(x\in X(k)\), we obtain
\[
\pi^{\mathrm{loc}}(X,x)
\simeq D_k\bigl(\operatorname{Pic}(X)[p^\infty]\bigr)
\simeq  D_k(\mathbb Q_p/\mathbb Z_p)^{g}
\times
(\bigtimesS_{j=1}^{s} D_k(\mathbb Z/p^{b_j}\mathbb Z) )
\simeq (\varprojlim_{e,[p]}\mu_{p^e})^{g}
\times
(\bigtimesS_{j=1}^{s} \mu_{p^{b_j}} ).
\]
\end{proof}

\section{Smooth Frobenius-split rationally chain connected varieties}
\begin{Notation}[\cite{Ber86}]
\label{def:rigid-cohomology}
Let $k$ be a perfect field of characteristic $p>0$,
$W(k)$ its ring of Witt vectors, and $K=W(k)[1/p]$.
For a separated $k$-scheme $X$ of finite type, denote by
$H^i_{\mathrm{rig}}(X/K)$ its $i$-th rigid cohomology
group, endowed with natural Frobenius action.
For an interval $I\subseteq\mathbb R$, write
$H^i_{\mathrm{rig}}(X/K)_I$ for the direct summand
with Frobenius slopes in $I$.
In particular, $H^i_{\mathrm{rig}}(X/K)_{[0]}$ denotes
the slope-zero part.
\end{Notation}

We write $\operatorname{CH}_j(Y)$ for the Chow group
of $j$-dimensional cycles on $Y$ modulo rational
equivalence. We recall the following theorem of Esnault.

\begin{Lemma}[{\cite[Theorem~1.1]{Esnault03}}]\label{lem:esnault}
Let $k$ be a perfect field of characteristic $p>0$, 
$X$ a smooth projective variety over $k$. If the Chow group of
$0$-cycles $\operatorname{CH}_0(X\times_k \overline{k(X)})\simeq \mathbb{Z}$,
then $H^i_{\mathrm{rig}}(X/K)_{\left[0,1\right)}=0$ 
for $i>0$.
\end{Lemma}

\begin{Lemma}\label{lem:stable-euler}
Let $k$ be a perfect field of characteristic $p>0$, 
$X$ a proper scheme over $k$, $K=W(k)[1/p]$.
Write $H^i(X,\mathcal O_X)_{\mathrm{st}}
:=
\bigcap_{e\geq0}
\operatorname{Im}\left(
F^e:H^i(X,\mathcal O_X)
\longrightarrow H^i(X,\mathcal O_X)
\right)$. Then
\[
\sum_{i\geq 0}(-1)^i
\dim_k H^i(X,\mathcal O_X)_{\mathrm{st}}
=
\sum_{i\geq 0}(-1)^i
\dim_K H^i_{\mathrm{rig}}(X/K)_{[0]}.
\]
\end{Lemma}

\begin{proof}

For $m\geq1$, define
$H^i(X,W_m\mathcal O_X)_{\mathrm{st}}
:=\bigcap_{a\geq0}\operatorname{Im}\bigl(
F^a\colon H^i(X,W_m\mathcal O_X)\to H^i(X,W_m\mathcal O_X)
\bigr).$
Since $X$ is proper, \cite[Definition~1.4.1]{Chatzistamatiou2012}
defines
\[
H^i(X,W\mathcal O_X)_{\mathrm{st}}
:=\varprojlim_m H^i(X,W_m\mathcal O_X)_{\mathrm{st}},
\]
with transition maps induced by the Witt restriction maps
$W_{m+1}\mathcal O_X\to W_m\mathcal O_X$.
By \cite[Corollary~1.4.1]{Chatzistamatiou2012},
$H^i(X,W\mathcal O_X)_{\mathrm{st}}$ is a finitely generated $W(k)$-module.
Taking $n=1$ in
\cite[Proposition~1.4.2]{Chatzistamatiou2012},
we obtain a long exact sequence
\[
\cdots\rightarrow H^i(X,W\mathcal O_X)_{\mathrm{st}}\xrightarrow{p}H^i(X,W\mathcal O_X)_{\mathrm{st}}
\rightarrow H^i(X,\mathcal O_X)_{\mathrm{st}}
\rightarrow H^{i+1}(X,W\mathcal O_X)_{\mathrm{st}}\xrightarrow{p}H^{i+1}(X,W\mathcal O_X)_{\mathrm{st}}
\rightarrow\cdots
\]
This yields the short exact sequence
\[
0\longrightarrow H^i(X,W\mathcal O_X)_{\mathrm{st}}/pH^i(X,W\mathcal O_X)_{\mathrm{st}}
\longrightarrow H^i(X,\mathcal O_X)_{\mathrm{st}}
\longrightarrow H^{i+1}(X,W\mathcal O_X)_{\mathrm{st}}[p]\longrightarrow 0,
\]
where $H^i(X,W\mathcal O_X)_{\mathrm{st}}[p]:=\ker(p\colon H^i(X,W\mathcal O_X)_{\mathrm{st}}\to H^i(X,W\mathcal O_X)_{\mathrm{st}})$.

Since $W(k)$ is a discrete valuation ring and $H^i(X,W\mathcal O_X)_{\mathrm{st}}$
is a finitely generated $W(k)$-module, the structure
theorem for finitely generated modules over a
principal ideal domain gives
\[
\dim_k(H^i(X,W\mathcal O_X)_{\mathrm{st}}/pH^i(X,W\mathcal O_X)_{\mathrm{st}})
=\operatorname{rank}_{W(k)} H^i(X,W\mathcal O_X)_{\mathrm{st}}+\dim_k H^i(X,W\mathcal O_X)_{\mathrm{st}}[p].
\]
It follows that
\[
\dim_k H^i(X,\mathcal O_X)_{\mathrm{st}}
=\operatorname{rank}_{W(k)} H^i(X,W\mathcal O_X)_{\mathrm{st}}
+\dim_k H^i(X,W\mathcal O_X)_{\mathrm{st}}[p]+\dim_k H^{i+1}(X,W\mathcal O_X)_{\mathrm{st}}[p].
\]
Since $H^{0}(X,W\mathcal O_X)_{\mathrm{st}}[p]=0$ and $H^i(X,W\mathcal O_X)_{\mathrm{st}}=0$ for $i>\dim X$,
the torsion terms cancel upon taking alternating sums.
Consequently,
\[
\begin{aligned}
\sum_{i\geq 0}(-1)^i
\dim_k H^i(X,\mathcal O_X)_{\mathrm{st}}
&=\sum_{i\geq 0}(-1)^i\operatorname{rank}_{W(k)} H^i(X,W\mathcal O_X)_{\mathrm{st}}\\
&=\sum_{i\geq 0}(-1)^i\dim_K (H^i(X,W\mathcal{O}_X)_{\mathrm{st}}
     \otimes_{W(k)} K)\\
&=\sum_{i\geq 0}(-1)^i
\dim_K H^i_{\mathrm{rig}}(X/K)_{[0]},
\end{aligned}
\]
where the last equality follows from
\cite[Proposition~1.5.1]{Chatzistamatiou2012}.
This completes the proof.
\end{proof}

\begin{Theorem}\label{prop:rcc-euler-etale}\label{thm:main}
Let $k$ be an algebraically closed field of characteristic $p>0$, $X$ a smooth projective Frobenius-split RCC variety over $k$, $x\in X(k)$.
Then 
\[
    \chi(X,\mathcal O_X)=1,\qquad
    \pi_1^{\mathrm{\acute et}}(X,x)=1,
    \qquad
    \pi^{\mathrm S}(X,x)
    \simeq
    \pi^{\mathrm N}(X,x)
    \simeq
    \pi^{\mathrm{loc}}(X,x)=1.
\]
\end{Theorem}

\begin{proof}
We first prove $\chi(X,\mathcal O_X)=1$. Set $\Omega=\overline{k(X)}$, $W=W(k)$ and
$K=W[1/p]$.
Since $X$ is rationally chain connected, the degree map
$\operatorname{CH}_0(X_\Omega)\xrightarrow{\sim}\mathbb Z$
is an isomorphism
\cite[paragraph preceding Corollary~1.3]{Esnault03}.
By Lemma~\ref{lem:esnault},
$H^i_{\mathrm{rig}}(X/K)_{[0]}=0
$ for any $i>0.$
Moreover, since $X$ is geometrically connected,
$H^0_{\mathrm{rig}}(X/K)_{[0]}\simeq K.$
Since $X$ is Frobenius-split, by Lemma~\ref{u:A2.1}(1), Frobenius acts injectively
on $H^i(X,\mathcal O_X)$. Since $k$ is perfect
and these cohomology groups are finite-dimensional,
Frobenius acts bijectively. Hence
$H^i(X,\mathcal O_X)_{\mathrm{st}}
=H^i(X,\mathcal O_X).$
Applying Lemma~\ref{lem:stable-euler}, we obtain
\[
\begin{aligned}
\chi(X,\mathcal O_X)
&=\sum_{i\geq0}(-1)^i
  \dim_k H^i(X,\mathcal O_X)\\
&=\sum_{i\geq0}(-1)^i
  \dim_k H^i(X,\mathcal O_X)_{\mathrm{st}}\\
&=\sum_{i\geq0}(-1)^i
  \dim_K H^i_{\mathrm{rig}}(X/K)_{[0]}\\
&=\dim_K H^0_{\mathrm{rig}}(X/K)_{[0]}\\
&=1.
\end{aligned}
\]

We then prove $\pi_1^{\mathrm{\acute et}}(X,x)=1.$ Let $f:Y\to X$ be a connected finite
\'etale Galois cover of degree $d$.
Then $Y$ is smooth and projective, and rationally
chain connected, by \cite[Lemma~3.11]{AB16}. 
Since the Frobenius square of an \'etale morphism is Cartesian \cite[Tag~0EBS]{stacks}, we have $ f^*F_{X*}\mathcal{O}_X\simeq F_{Y*}f^*\mathcal{O}_X\simeq  F_{Y*}\mathcal{O}_Y$.
Pulling back a Frobenius splitting of $X$ along $f$ gives the Frobenius splitting of $Y$ displayed below.
$$ \mathcal{O}_Y\simeq f^*\mathcal{O}_X\hookrightarrow f^*F_{X*}\mathcal{O}_X\simeq F_{Y*}\mathcal{O}_Y \rightarrow \mathcal{O}_Y\simeq f^*\mathcal{O}_X .$$ 
Thus $Y$ is a smooth projective Frobenius-split RCC variety. The first part of the proof gives $\chi(Y,\mathcal O_Y)=1.$

Since $f$ is finite \'etale, we have
$T_Y\simeq f^*T_X$ and $
\operatorname{td}(T_Y)=f^*\operatorname{td}(T_X).$
By Hirzebruch--Riemann--Roch and the
projection formula,
\[
\begin{aligned}
\chi(Y,\mathcal O_Y)
&=\deg\bigl(\operatorname{td}(T_Y)\cap[Y]\bigr)_0\\
&=\deg\bigl(f^*\operatorname{td}(T_X)\cap[Y]\bigr)_0\\
&=\deg\bigl(\operatorname{td}(T_X)\cap f_*[Y]\bigr)_0\\
&=d\cdot\deg\bigl(\operatorname{td}(T_X)\cap[X]\bigr)_0\\
&=d\cdot\chi(X,\mathcal O_X).
\end{aligned}
\]
Consequently,
$1=\chi(Y,\mathcal O_Y)
=d\cdot\chi(X,\mathcal O_X)=d,$
so $d=1$. Thus every connected finite
\'etale Galois cover of $X$ is trivial, and hence
$\pi_1^{\mathrm{\acute et}}(X,x)=1.$
Proposition~\ref{prop:nonzero-euler-local} therefore gives
$\pi^{\mathrm{loc}}(X,x)=1$.
Since $\pi_1^{\mathrm{\acute et}}(X,x)=1$,
every numerically flat vector bundle on $X$ is
$F$-trivial by \cite[Proposition~8.2]{Lan12}.
Hence
\[
    \pi^{\mathrm S}(X,x)
    \simeq\pi^{\mathrm N}(X,x)
    \simeq\pi^{\mathrm{loc}}(X,x)=1.\qedhere
\]
\end{proof}

\begin{Corollary}
\label{cor:fano-fregular-fundamental-groups}
Let $k$ be an algebraically closed
field of characteristic $p>11$, $X$ a smooth projective Fano threefold over $k$, $x\in X(k)$. Then 
$\chi(X,\mathcal O_X)=1$, $\pi_1^{\mathrm{\acute et}}(X,x)=1$, 
$\pi^{\mathrm S}(X,x)
\simeq\pi^{\mathrm N}(X,x)\simeq\pi^{\mathrm{loc}}(X,x)=1$.
\end{Corollary}

\begin{proof}
 $X$ is Frobenius-split by \cite[Theorem~1.1(1) and Remark~1.2]{Tan26FanoSplit}, and it is RCC by \cite[Chapter~V, Theorem~2.13]{SplKollar}. The assertion follows from Theorem~\ref{thm:main}.
\end{proof}

\begin{Example}
\label{ex:rcc-fsplit-picard-torsion}
Let $k$ be an algebraically closed field of characteristic $p>0$.
There exists a normal projective Frobenius-split threefold $X$ over
$k$ that is rationally chain connected and carries a line bundle
of exact order $p$. In particular,
$  \operatorname{Pic}(X)[p^\infty]\ne 0.$
\end{Example}
\begin{proof}
Let \(E/k\) be an ordinary elliptic curve. Its relative Frobenius morphism \(F_{E/k}:E\to E^{(p)}\) is a torsor under \(G=\ker F_{E/k}\simeq\mu_p\). Choose an ample line bundle \(M\) on \(E^{(p)}\) sufficiently positive that \(A=F_{E/k}^*M\) gives a projectively normal embedding of \(E\) by \cite[Corollary to Theorem~6, p.~55]{Mum70}. Set
$$R=\bigoplus_{n\ge 0}H^0(E,A^{\otimes n}),\qquad S=R\otimes_k R,\qquad Y=\operatorname{Proj}S, $$
where \(S\) has the total grading. The expression $A=F_{E/k}^*M$  endows \(A\) with its natural \(G\)-linearization, which induces a $G$-action on $R$ and $S$, and hence on $Y$.
Write $R=k[x_0,\ldots,x_N]/I(x)$ for the homogeneous coordinate ring
of the given embedding of $E$. Using $y_0,\ldots,y_N,I(y)$ for the
second copy of $E$, we have
\[
  S=R\otimes_k R
   \simeq k[x_0,\ldots,x_N,y_0,\ldots,y_N]/(I(x)+I(y)).
\]
Hence \(Y\) is the projective join of two copies \(E_1,E_2\) of \(E\) in disjoint coordinate subspaces. It is a normal integral projective variety of dimension $3$, because \(R\) is a normal domain, and the tensor product of these geometrically
normal integral $k$-algebras is again a normal domain. Choose nonzero coordinate representatives $u,v\in k^{N+1}$ for
$[u],[v]\in E(k)\subset \mathbb{P}^N_k$, then
\[
  Y(k)=
  \bigl\{[\lambda u:\mu v]\mid ([u],[v])\in E(k)\times E(k), [\lambda:\mu]\in\mathbb P^1(k)\bigr\}.
\]
We identify $E_1(k)=\bigl\{[u: 0]\mid [u]\in E(k)\bigr\}$, $E_2(k)=\bigl\{[0: v]\mid [v]\in E(k)\bigr\}$.

The diagonal \(G\)-action on \(Y\) is free. Indeed, the coordinate projections
\[ Y\setminus E_2 \longrightarrow E: [\lambda u:\mu v]\mapsto [u],\qquad Y\setminus E_1 \longrightarrow E: [\lambda u:\mu v]\mapsto [v], \]
are \(G\)-equivariant, and the two open subsets cover \(Y\). A stabilizer on either open therefore lies in the trivial stabilizer of the corresponding point of \(E_i\). This argument holds on points valued in any test scheme, so it proves freeness for the group scheme \(G\). 

Set $X:=Y/G$. By \cite[Tag~07S7]{stacks}, the quotient
map $q:Y\to X$ is a finite faithfully flat $G$-torsor.
Since the $G$-action preserves the grading of $S$
and $f^p\in S^G$ for every homogeneous $f\in S$,
we have
$  \bigl((S_{f^p})_0\bigr)^G
  =\bigl((S^G)_{f^p}\bigr)_0.$
Thus, applying \cite[Tag~03BM]{stacks} to the
invariant affine open cover
$\{D_+(f^p)\}_{f\in S_1}$ yields
$X\simeq\operatorname{Proj}(S^G)$.
Since $S^p\subseteq S^G\subseteq S$ and $S$ is
finite over $S^p$, the algebra $S^G$ is finitely
generated over $k$. Moreover, $S^G$ is normal
since $S$ is normal. Hence $X$ is normal and projective.

We first show that $X$ is Frobenius-split.
For every $n\geq 0$, the projection formula gives a map
\[
  F_{E*}(A^{\otimes pn})
  \simeq A^{\otimes n}\otimes F_{E*}\mathcal O_E
  \xrightarrow{\operatorname{id}\otimes\sigma_E}
  A^{\otimes n},
\]
where $\sigma_E$ is the Frobenius splitting of $E$.
Taking global sections, we obtain maps
$  F_*R_{pn}\longrightarrow R_n.$
Together with the zero maps on the homogeneous components
of degrees not divisible by $p$, these maps define a
graded Frobenius splitting
$  \sigma_R\colon F_*R\longrightarrow R.$

 Over the perfect field \(k\), tensoring two copies of this splitting gives a graded Frobenius splitting $\sigma_S$ of \(S\).
The weight-zero projection $\operatorname{pr}_0\colon
S\to S^G$ is $S^G$-linear and preserves the total grading. Hence
\[
  \sigma_{S^G}\colon F_*(S^G)\hookrightarrow F_*S
  \xrightarrow{\sigma_S} S
  \xrightarrow{\operatorname{pr}_0} S^G
\]
is $S^G$-linear and sends $F_*1$ to $1$. Thus it's a Frobenius splitting of
$S^G$ and sends $F_*(S^G_{pn})$ into $S^G_n$, which induces a Frobenius splitting of $X$.

We next show that $X$ is RCC. Every geometric point of \(Y\) lies on a line joining \(E_1\) to \(E_2\). Given two such points, choose a joining line through each and connect an \(E_1\)-endpoint of the first line to an \(E_2\)-endpoint of the second. These three lines form a rational chain. Their images under \(q\) show that \(X\) is rationally chain connected.

Finally, we show that 
 $ \operatorname{Pic}(X)[p^\infty]\ne 0.$
Since $q:Y\to X$ is a $\mu_p$-torsor,
$q_*\mathcal O_Y$ is a strongly
$\mathbb Z/p\mathbb Z$-graded $\mathcal O_X$-algebra
\[
  q_*\mathcal O_Y
  =\bigoplus_{i\in\mathbb Z/p\mathbb Z}L_i,
  \qquad L_0=\mathcal O_X,
\]
where each $L_i$ is invertible and multiplication
induces isomorphisms
$L_i\otimes L_j\simeq L_{i+j}$.
Consequently, $L_i^{\otimes p}\simeq\mathcal O_X$
for every $i\in\mathbb Z/p\mathbb Z$.
Moreover, since $Y$ is integral and projective over the algebraically closed
field $k$, we have $H^0(Y,\mathcal O_Y)=k$. Constants have weight zero,
so for any $i\neq 0,$
\[
  H^0(X,L_i)
  = H^0(X,q_*\mathcal O_Y)_i
  = H^0(Y,\mathcal O_Y)_i
  = 0.
\]
The trivial line bundle has a nonzero global section, so
$L_i\not\simeq\mathcal O_X$ for any $i\neq 0$. In particular,
$\pi^{\mathrm{loc}}(X,x)\neq 1$
for every $x\in X(k)$.
\end{proof}

\section{Splinters and rationally chain connected varieties}
\label{sec:splinters-rcc}

\begin{Theorem}
\label{thm:splinters-semiample-mori-dream}
\label{cor:splinters-semiample-rcc}
Let $k$ be an algebraically closed field of characteristic $p>0$, $X$ a normal projective $\Q$-Gorenstein splinter over $k$. Assume that $-K_X$ is semiample. Then $X$ is globally $F$-regular and RCC. 
\end{Theorem}
\begin{proof}
Choose $m>0$ such that $-mK_X$ is Cartier and base-point-free.
The Stein factorization of the associated morphism gives a surjection
$f:X\to Y$ onto a normal projective variety and an ample Cartier
divisor $A$ on $Y$ with
\[
  f_*\mathcal{O}_X=\mathcal{O}_Y,
  \qquad -mK_X\sim f^*A.
\]
Let $\eta$ be the generic point of $Y$ and $T=X_\eta$.
Since $X$ is normal, so is its generic fiber $T$.
Moreover, $T$ is a proper integral splinter by
\cite[Lemma~4.3]{SplKV}.
Moreover, $X$ is Cohen--Macaulay by
\cite[Proposition~3.5]{SplKV}.
The canonical class of $T$ is the restriction of the relative canonical
class of $f$ in codimension one. Indeed, over a smooth dense open of
$Y$ where $f$ is flat, the relative dualizing sheaf on the Gorenstein
locus is $\omega_X\otimes f^*\omega_Y^{-1}$.
Since $T$ is normal, it is regular in codimension one.
Hence the relative Gorenstein locus of $f$ contains
all codimension-one points of $T$.
By compatibility of the relative dualizing sheaf with
base change, and since the factor from $Y$ becomes
trivial on $T$, taking $m$-th reflexive powers and
extending across codimension at least two by normality,
we obtain
\[
  mK_T\sim (mK_X)|_T\sim 0.
\]
By \cite[Proposition~9.5]{SplKV}, a positive-dimensional connected
proper splinter has non-torsion canonical class. Thus $\dim T=0$.
Since $H^0(T,\mathcal{O}_T)=k(Y)$ by the equality $f_*\mathcal{O}_X=\mathcal{O}_Y$, we have
$k(X)=k(Y)$, so $f$ is birational.

Choose $K_Y=f_*K_X$ and write $-mK_X=f^*A+\operatorname{div}_X(u)$
for $u\in k(X)^\times=k(Y)^\times$. Pushing forward and then pulling
back gives
\[
  -mK_Y=A+\operatorname{div}_Y(u),
  \qquad K_X=f^*K_Y.
\]
In particular, $-K_Y$ is ample and $\Q$-Cartier. By
\cite[Lemma~5.1(i)]{SplKV}, $Y$ is a splinter because
$f_*\mathcal{O}_X=\mathcal{O}_Y$. 
Since $Y$ is of finite type over $k=\bar{k}$, the variety $Y$ is an F-finite and $\mathbb{Q}$-Gorenstein splinter. Hence its local rings are strongly F-regular
by \cite[Proposition~3.5]{SplKV}, and the absolute Frobenius of $Y$ is finite and split. Thus $Y$ is globally $F$-regular by
\cite[Theorem~1.5]{SplKT}. The equality $K_X=f^*K_Y$ now gives
global $F$-regularity of $X$ by \cite[Proposition~2.11]{SplHX},
applied to the pair $(Y,0)$. \cite[Theorem~1.1]{SplJLR} implies that $X$ is RCC.
\end{proof}

\begin{Corollary}
\label{cor:splinters-picard-number-one}
Let $k$ be an algebraically closed field of characteristic $p>0$, $X$ a projective $\Q$-Gorenstein splinter over
$k$ with Picard number $\rho(X)=1$. Then $X$ is globally $F$-regular and RCC.
\end{Corollary}
\begin{proof}
Set $n=\dim X>0$, where positivity follows from $\rho(X)=1$.
By \cite[Lemma~9.2 and Proposition~9.5]{SplKV}, there is a
nonzero effective Weil divisor $D\sim -(p-1)K_X$.
Here $D$ is $\Q$-Cartier by the hypothesis on $K_X$.
For an ample Cartier divisor $H$, we have
  $(-K_X)\cdot H^{n-1}>0.$
Since $\rho(X)=1$, the numerical class of $-K_X$ is a positive
multiple of the class of $H$. Hence $-K_X$ is ample.
By Theorem~\ref{thm:splinters-semiample-mori-dream},
$X$ is globally $F$-regular, and it is RCC by
\cite[Theorem~1.1]{SplJLR}.
\end{proof}

\begin{Remark}
\label{rem:RCC-Fsplit-not-splinter}
A smooth projective Frobenius-split rationally chain
connected variety need not be a splinter.

Indeed, for any algebraically closed field $k$ of characteristic $p>0$, let $C\subseteq\mathbb P^2_k$ be an ordinary
elliptic curve, $D\subseteq\mathbb P^2_k$
a general cubic curve meeting $C$ transversely
at nine distinct points, $X$ the blow-up of
$\mathbb P^2_k$ at these nine points.
Since $X$ is a smooth projective rational surface,
it is rationally chain connected. Moreover, $X$ is
Frobenius-split by \cite[Remark~11.6]{SplKV},
whereas it is not a splinter by
\cite[Proposition~11.10(ii)]{SplKV}.
\end{Remark}
\begin{Remark}
\label{rem:low-dimensional-splinters}
For any algebraically closed field $k$ of characteristic $p>0$,
a proper integral curve over $k$ is a splinter if and only if it is
isomorphic to $\PP^1_k$ \cite[\S11]{SplKV} and every proper integral
splinter surface over $k$ is rational
\cite[Proposition~11.1]{SplKV}. Consequently, proper integral
splinters of dimension one or two are rationally chain connected.
Let $X$ be a smooth projective splinter over $k$
and $x\in X(k)$. Assume that either $\dim X\leq 2$
or $-K_X$ is semiample.
By Theorem~\ref{cor:splinters-semiample-rcc} and Theorem~\ref{thm:main} we have
\[
  \pi^{\mathrm S}(X,x)\simeq
  \pi^{\mathrm N}(X,x)\simeq
  \pi^{\mathrm{loc}}(X,x)= 1.
\]
This gives an alternative proof of
\cite[Theorem~8.3(ii)]{SplKV} in these cases and
further establishes the triviality of the
$S$-fundamental group scheme.
\end{Remark}

In view of Theorem~\ref{thm:splinters-semiample-mori-dream}
and Remark~\ref{rem:low-dimensional-splinters}, it is
natural to ask the following question.

\begin{Question}
Let $k$ be an algebraically closed field of
characteristic $p>0$. Is every projective splinter
over $k$ rationally chain connected?
\end{Question}

\noindent\textbf{AI disclosure.}\enspace
The authors used AI tools to check proofs for potential errors and
assist in constructing some examples. The authors take full
responsibility for the mathematical results, proofs, examples, and
final text.

\end{document}